\documentclass[11pt,reqno]{amsart}

\usepackage[T1]{fontenc}
\usepackage{lmodern}
\usepackage{amsmath,amssymb}
\usepackage[letterpaper,textwidth=5.8in,textheight=8.35in]{geometry}
\usepackage[hidelinks]{hyperref}
\usepackage{paralist}

\newtheorem{theorem}{Theorem}
\newtheorem{lemma}[theorem]{Lemma}

\theoremstyle{definition}

\newtheorem{claim}{Claim}

\newcommand{\Q}{\mathcal Q}
\newcommand{\K}{\mathcal K}
\newcommand{\C}{\mathcal C}
\newcommand{\A}{\mathbf A}

\newcommand{\bx}{\mathbf x}
\newcommand{\bz}{\mathbf z}
\newcommand{\bw}{\mathbf w}
\newcommand{\ba}{\mathbf a}

\newcommand{\AEo}{AE\textsubscript{$\omega$}}
\newcommand{\Sop}{\mathsf S}
\newcommand{\Pop}{\mathsf P}
\newcommand{\HQ}{\mathsf H_{\Q}}
\newcommand{\SC}{\mathsf S_{\cap}}

\newcommand{\Mod}{\operatorname{Mod}}
\newcommand{\domQ}{\operatorname{dom}_{\Q}}

\title[First-order approximations of AE-sentences]
{First-order approximations of infinitary AE-sentences}
\author{Miguel Campercholi}
\address{Facultad de Matem\'atica, Astronom\'ia, F\'isica y Computaci\'on, Universidad Nacional de C\'ordoba, C\'ordoba, Argentina}
\email{miguel.campercholi@unc.edu.ar}
\author[Diego Casta\~no]{Diego Casta\~no\textsuperscript{*}}
\thanks{\textsuperscript{*}Corresponding author: \href{mailto:diego.castano@uns.edu.ar}{diego.castano@uns.edu.ar}.}
\address{Departamento de Matem\'atica, Universidad Nacional del Sur (UNS), Bah\'ia Blanca, Argentina}
\email{diego.castano@uns.edu.ar}

\begin{document}
\begin{abstract}
We study classes of algebras axiomatized by conditions requiring that,
for every finite tuple of parameters, a possibly infinite system of
equations has a unique solution. Let $\Q$ be a quasivariety and
$\K\subseteq\Q$ such that every algebra in $\Q$ embeds into a member
of $\K$. We prove that if $\K$ can be axiomatized relative to $\Q$
by such conditions, then it can also be axiomatized by first-order
sentences, each involving only finitely many equations and variables.
We describe how these finite conditions fit together to recover the
original infinitary axioms. We also characterize these classes by
closure under direct products, nonempty intersections of subalgebras,
and homomorphic images that belong to $\Q$, removing a cardinality
assumption from an earlier preservation theorem. Finally, we show
that no fixed collection of first-order sentences can characterize
all these classes by axiomatizability using its subsets.
\end{abstract}

\maketitle

\section{Introduction}

Recall that an AE-sentence is
an expression of the form
$$
 \forall x_1\ldots x_n\,\exists!z_1\ldots z_m\,
                 \alpha(\bx,\bz),
$$
where $\alpha$ is a finite conjunction of equations. A generalized
AE-sentence has the same form, except that both the number of
existential quantifiers and of equations in $\alpha$ are allowed
to be infinite. When these are at most countable, we speak of an
\AEo{}-sentence.

The nomenclature is due to the fact that a model of an AE-sentence can be ``algebraically expanded'' with the operations defined by the matrix of the sentence. For example, any monoid satisfying the sentence $\forall x \exists! z \, (x \cdot z = 1)$ can be expanded into a group. AE-sentences and their induced operations have been the subject of several articles \cite{CamVag_AlgExpCla_2009, CamVag_AlgFun_2011, CamVag_AlgFunQuaAlg_2014, CamVag_ImpFunTheAlgCloFie_2011} and have served as a tool to investigate different kinds of problems in Universal Algebra and Clone Theory \cite{CamVag_ImpDefQuaDis_2012, CaiCamKeaSanSzeVag_EveMinDuaDisVar_2021, CamCasVag_EmbLinCloAlgI}.

In this article we continue the study of axiomatizability by generalized AE-sentences started in \cite{CasCamVag_PreTheAeSen_2025}. Let $\Q$ be a quasivariety and $\K\subseteq\Q$ such that
$\Sop(\K)=\Q$. In \cite[Theorem~13]{CasCamVag_PreTheAeSen_2025} we proved that
axiomatizability of $\K$ relative to $\Q$ by generalized
AE-sentences is equivalent to axiomatizability by \AEo{}-sentences.
We also gave a characterization in terms of closure under homomorphic
images belonging to $\Q$, intersections, and products, together
with a cardinality condition called ``local smallness''.

Our main goal is to provide a first-order characterization of these classes. To this end, we introduce {\em primitive-positive expansion sentences} (PPE-sentences, for short), which are sentences of the form
$$
\forall\bx\,\exists!\bz\,\exists\bw\,\alpha(\bx,\bz,\bw),
$$
where $\bx$, $\bz$, and $\bw$ are finite sequences of variables and $\alpha$ is a finite conjunction of equations. We also introduce an order-like relation $\triangleleft$ on PPE-sentences, defined in terms of their syntactic form. Our main result states that $\K$ is axiomatizable relative to $\Q$ by generalized AE-sentences if and only if it is axiomatizable relative to $\Q$ by a $\triangleleft$-serial set $\Gamma$ of PPE-sentences, meaning that for every $\varphi\in\Gamma$ there is $\psi\in\Gamma$ such that $\varphi\triangleleft\psi$. In particular, $\K$ is a first-order class.

The $\triangleleft$-seriality condition is a property of a set of PPE-sentences rather than a restriction on the syntactic form of its members. It is therefore natural to ask whether the classes characterized by our theorem can be axiomatized by sentences of a prescribed syntactic form. We answer this question negatively, obtaining a result analogous to Rabin's theorem \cite{Rab_ClaModSetSenIntPro_1962} on classes of structures with the intersection property.

%

As a further contribution, we prove that the aforementioned local smallness condition can be omitted from both Theorem~13 and Theorem~16 in \cite{CasCamVag_PreTheAeSen_2025}.

\section{PPE-sentences and their limits}

Throughout this section $L$ is a first-order language with equality. Boldface capital letters denote
structures, and the corresponding non-bold letters stand for their universes. All sequences considered are assumed to be well ordered and are written in lowercase boldface. A {\em generalized AE-sentence} is a formal expression
$$
 \forall\bx\,\exists!\bz\,
             \bigwedge\Delta(\bx,\bz),
$$
where $\bx$ is a finite sequence of variables, $\bz$ is a
possibly infinite sequence, and $\Delta$ is a set of atomic formulas.
An $L$-structure $\A$ satisfies this expression if for each
$\ba\in A^{|\bx|}$ there is a unique sequence $\mathbf b$ from $A$ such that $\A\vDash\Delta(\ba,\mathbf b)$. We call it an {\em \AEo{}-sentence} if both $\bz$ and $\Delta$
are at most countable. A {\em PPE-sentence} has the form
$$
 \forall\bx\,\exists!\bz\,\exists\bw\,
                  \bigwedge\Delta(\bx,\bz,\bw),
$$
where all three tuples and $\Delta$ are finite and $\bz$ is nonempty.
Thus, for every value of $\bx$ there is exactly one value of $\bz$
that extends to a solution of $\Delta$. The blocks of variables are
pairwise disjoint. We permit empty conjunctions and vacuous
quantification. A generalized AE-sentence with empty existential block
can be put in the form with a nonempty block by adjoining a fresh
universal variable $x$, a fresh existential variable $z$, and
the equation $z=x$. Adding $z=z$ for every unused existential
variable gives the convention of \cite{CasCamVag_PreTheAeSen_2025}.

For a sentence $\varphi$ of either kind, let $E(\varphi)$ and $U(\varphi)$ denote its existence and uniqueness conditions, respectively.
For a PPE-sentence as above, $U(\psi)$ is the universal closure of
$$
 \left(\bigwedge\Delta(\bx,\bz,\bw)\ \land\
       \bigwedge\Delta(\bx,\bz',\bw')\right)
           \ \longrightarrow\ \bz=\bz',
$$
where equality on tuples is coordinatewise. The uniqueness condition
for a generalized AE-sentence is interpreted in the same way, with
possibly infinite tuples and conjunctions. Both uniqueness conditions are universal sentences, and thus preserved by substructures.

For a PPE-sentence $\psi$, write $u(\psi),e_!(\psi),e(\psi)$
for its sets of universal, unique existential, and ordinary existential
variables, and $\Delta_\psi$ for its set of atomic conjuncts.
We write $\psi\triangleleft\chi$ if
$$
 u(\psi)=u(\chi),\qquad
 e_!(\psi)\cup e(\psi)\subseteq e_!(\chi),\qquad
 \Delta_\psi\subseteq\Delta_\chi.
$$
This is a transitive relation on PPE-sentences. A set $\Gamma$ of PPE-sentences is {\em $\triangleleft$-directed} if for every $\psi, \chi \in \Gamma$ there is $\eta \in \Gamma$ with $\psi \triangleleft \eta$ and $\chi \triangleleft \eta$. Note that if $\Gamma$ is $\triangleleft$-directed, then $u(\psi) = u(\chi)$ for all $\psi, \chi \in \Gamma$.

Assuming a set $\Gamma$ of PPE-sentences is $\triangleleft$-directed, a {\em limit} of $\Gamma$ is a generalized AE-sentence $\forall \mathbf{x} \exists! \mathbf{z} \, \bigwedge \Delta(\mathbf{x},\mathbf{z})$ such that
\begin{compactitem}
	\item $\mathbf{x}$ is an enumeration of $u(\psi)$ for every $\psi \in \Gamma$,
	\item $\mathbf{z}$ is an enumeration of $\bigcup_{\psi \in \Gamma} e_!(\psi)$,
	\item $\Delta = \bigcup_{\psi \in \Gamma} \Delta_\psi$.
\end{compactitem}
Every $\triangleleft$-directed set of PPE-sentences has a limit, and any two such limits are logically equivalent. Thus, we may speak of {\em the} limit of a $\triangleleft$-directed set.

\begin{lemma}\label{lem:limit}
Let $\Gamma$ be a $\triangleleft$-directed set of PPE-sentences with limit $\varphi$. Then, the following hold:
\begin{enumerate}
	\item $\Gamma\vDash\varphi$.
	\item $E(\varphi)\vDash E(\psi)$ for every $\psi\in\Gamma$.
\end{enumerate}
\end{lemma}

\begin{proof}
We prove (1) and leave the straightforward proof of (2) to the reader.

Let $\A\vDash\Gamma$
and fix a sequence $\ba$ from $A$ for the universal variables.
For each $\psi\in\Gamma$, let $\sigma_\psi$ be the unique
assignment to $e_!(\psi)$ that can be extended to a solution of $\Delta_\psi$ when the universal variables are assigned $\ba$.

We claim that $\sigma_\eta$ extends $\sigma_\psi$ for every $\psi, \eta \in \Gamma$ with
$\psi\triangleleft\eta$. Indeed, $\sigma_\eta$ assigns values to all variables in $e_!(\psi) \cup e(\psi)$ and satisfies $\Delta_\psi$ when $\mathbf{x}$ is assigned $\mathbf{a}$. Hence, $\sigma_\eta$ and $\sigma_\psi$ must agree on $e_!(\psi)$. 

Since every pair of members of $\Gamma$ has a common successor,
the assignments $\sigma_\psi$ agree on their common domains.
Hence
$$
 \sigma:=\bigcup_{\psi\in\Gamma}\sigma_\psi
$$
is a well-defined assignment to the existential variables of
$\varphi$. Note that $\sigma$ is a solution of $\bigcup_{\psi \in \Gamma} \Delta_\psi$ when $\mathbf{x}$ is assigned $\mathbf{a}$. In fact, given $\psi\in\Gamma$, choose $\eta\in\Gamma$ with $\psi\triangleleft\eta$. As $\sigma$ extends
$\sigma_\eta$, it satisfies $\Delta_\psi$. This proves
$\A\vDash E(\varphi)$.

To establish uniqueness, let $\sigma'$ be another solution.
For each $\psi\in\Gamma$, the restriction of $\sigma'$ to $e_!(\psi)$
extends to a solution of $\Delta_\psi$, and therefore coincides
with $\sigma_\psi$. Thus $\sigma'=\sigma$.
\end{proof}

Under adequate circumstances a generalized AE-sentence can be broken down into a $\triangleleft$-directed set of PPE-sentences. 

\begin{theorem}\label{TEO:approx}
Let $\C$ be a class of structures closed under ultraproducts.
Let $\varphi$ be a generalized AE-sentence such that
$\C\vDash U(\varphi)$. Then, there is a $\triangleleft$-directed set
$\Gamma$ of PPE-sentences with limit $\varphi$ and such that:
\begin{enumerate}
	\item $\C\vDash U(\psi)$ for all $\psi\in\Gamma$,
	\item $\mathcal{C} \vDash \bigwedge \Gamma \leftrightarrow \varphi$.
\end{enumerate}
\end{theorem}

\begin{proof}
Write $$\varphi := \forall\bx\,\exists!\bz\,\bigwedge\Delta(\bx,\bz)$$
and assume $\bz$ is nonempty. Define $\Gamma$ to be the set of all PPE-sentences $\psi$ with $\Delta_\psi \subseteq \Delta$, universal block $\bx$, existential variables from $\bz$, and such that $\mathcal{C} \vDash U(\psi)$. 

\begin{claim} \label{CLAIM: compacidad}
	For every finite subset $V$ of variables from $\mathbf{z}$ and every finite subset $D$ of $\Delta$ there is $\psi \in \Gamma$ such that $V \subseteq e_!(\psi)$ and $D \subseteq \Delta_\psi$.
\end{claim}

Note that $$\mathcal{C} \vDash \bigwedge \Delta(\mathbf{x},\mathbf{z}) \land \bigwedge \Delta(\mathbf{x},\mathbf{z}') \rightarrow \bigwedge_{z \in V} z = z'.
$$ Since $\mathcal{C}$ is closed under ultraproducts, by compactness, there is a finite subset $\Delta_0$ of $\Delta$ such that $$\mathcal{C} \vDash \bigwedge \Delta_0(\mathbf{x},\mathbf{z}) \land \bigwedge \Delta_0(\mathbf{x},\mathbf{z}') \rightarrow \bigwedge_{z \in V} z = z'.
$$ Put $\Delta_1 := \Delta_0 \cup D$. Let $\mathbf{v}$ list the variables from $V$ and $\bw$ list the variables from $\bz$ that occur in $\Delta_1$
and are outside $V$. Then
$$\psi := \forall\bx\,\exists!\mathbf{v}\,\exists\bw\,\bigwedge\Delta_1$$ is a PPE-sentence such that $\C \vDash U(\psi)$. Hence, $\psi \in \Gamma$ and the claim is proved.

We show next that $\Gamma$ is $\triangleleft$-directed. Fix $\psi,\chi\in\Gamma$, take $V$
as the set of all their existential variables, and put
$D := \Delta_\psi\cup\Delta_\chi$. Applying Claim~\ref{CLAIM: compacidad} with $V$ and $D$ gives
the desired successor.

Finally, (1) holds by construction, and since Claim~\ref{CLAIM: compacidad} says that $\varphi$ is the limit of $\Gamma$, (2) follows from Lemma~\ref{lem:limit}.
\end{proof}

\section{Preservation theorems}

We now work in a fixed algebraic language $L$. For a class $\K$ of $L$-algebras, write $\Sop(\K)$ and $\Pop(\mathcal{K})$ for the closures of $\mathcal{K}$ under subalgebras and direct products, respectively. We also consider the intersection-of-subalgebras operator: $$\SC(\mathcal{K}) := \{\mathbf{A} \cap \mathbf{B}: \mathbf{A},\mathbf{B},\mathbf{C}\in\mathcal{K}\text{ with } \mathbf{A} \leq \mathbf{C}, \mathbf{B} \leq \mathbf{C}, A \cap B \ne \emptyset\}$$ and, given a quasivariety $\mathcal{Q}$, let $$\HQ(\mathcal{K}) := \{h[\mathbf{A}]:\mathbf{A} \in \mathcal{K}, \mathbf{B} \in \mathcal{Q}\text{ and }h\colon \mathbf{A}\to \mathbf{B}\}.$$ 
For each $\mathbf{A} \in \mathcal{K}$ we define a closure operator $C_\mathbf{A}$ on $A$ by $$C_\mathbf{A}(S) := \bigcap \{B: \mathbf{B} \in \mathcal{K}, \mathbf{B} \leq \mathbf{A}, S \subseteq B\}.$$ 
When nonempty, $C_\A(S)$ is the universe of a subalgebra of $\mathbf{A}$ that we also denote by $C_\A(S)$. (Since in the sequel the class $\mathcal{K}$ is always clear from the context, we omit the explicit reference.)

We say that the class $\mathcal{K}$ has the {\em intersection property} if, whenever $\mathbf{A}\in\mathcal{K}$ and $\mathcal{S}\subseteq\Sop(\mathbf{A})$ has nonempty intersection, we have $\bigcap\mathcal{S}\in\mathcal{K}$. Of course, if $\mathcal{K}$ has the intersection property, then $C_\mathbf{A}(S) \in \mathcal{K}$ whenever it is nonempty. 

Let $\mathcal{Q}$ be a quasivariety, $\mathbf{A} \in \mathcal{Q}$ and $S \subseteq A$. Recall that the \emph{dominion} of $S$ in $\mathbf{A}$ with respect to $\mathcal{Q}$, denoted by $\domQ(S,\mathbf{A})$, is the set of all $a \in A$ such that, for every $\mathbf{B} \in
\mathcal{Q}$ and every pair of homomorphisms
$f,g:\mathbf{A}\to\mathbf{B}$, if $f$ and $g$ agree on $S$,
then they also agree on $a$.

\begin{lemma} \label{LEMA: K tiene la ip y cardinal de la capsula}
	Let $\Q$ be a quasivariety and $\K\subseteq\Q$ with
	$\Sop(\K)=\Q$. Suppose $\K$ is closed under $\HQ,\SC,\Pop$. Then
	\begin{enumerate}
		\item $\mathcal{K}$ has the intersection property.
		\item For every $\mathbf{A} \in \mathcal{K}$ and $S \subseteq A$ we have $$|C_\mathbf{A}(S)| \leq \max\{\aleph_0,|S|, |L|\}.$$
	\end{enumerate}
\end{lemma}

\begin{proof}
	By \cite[Proposition~6]{CasCamVag_PreTheAeSen_2025} the class $\mathcal{K}$ has the intersection property. We prove (2). Fix $\mathbf{A} \in \mathcal{K}$ and a nonempty $S \subseteq A$. Then, it follows from \cite[Lemma~11]{CasCamVag_PreTheAeSen_2025} that $$C_\A(S) = \domQ\bigl(S,C_\mathbf{A}(S)\bigr).$$ 
	Now, \cite[Corollary~3.3]{Cam_DomPriPosFun_2018} yields $|C_\mathbf{A}(S)| \leq \max\{\aleph_0,|S|,|L|\}$.
\end{proof}

A set $\Gamma$ of PPE-sentences is
\emph{$\triangleleft$-serial} if for each $\psi\in\Gamma$ there is
$\chi\in\Gamma$ with $\psi\triangleleft\chi$. Note that every $\triangleleft$-directed set is also $\triangleleft$-serial.

We are now in a position to present the main result of this note.

\begin{theorem}\label{TEO:main theorem}
Let $\Q$ be a quasivariety and $\K\subseteq\Q$ with
$\Sop(\K)=\Q$. The following conditions are equivalent.
\begin{enumerate}
 \item $\K$ is axiomatizable relative to $\Q$ by a set of generalized AE-sentences.
 \item $\K$ is axiomatizable relative to $\Q$ by a set of \AEo{}-sentences.
 \item $\K$ is axiomatizable relative to $\Q$ by a
       $\triangleleft$-serial set of PPE-sentences.
 \item $\K$ is closed under $\HQ$, $\SC$, $\Pop$.
\end{enumerate}
In particular, each of these conditions implies that $\K$ is
a first-order axiomatizable class.
\end{theorem}

\begin{proof}
(1)$\Rightarrow$(3). Let $\Phi$ be a set of generalized AE-sentences that axiomatizes $\mathcal{K}$ relative to $\mathcal{Q}$. Fix $\varphi \in \Phi$, and note that, since $U(\varphi)$ is universal and $\Sop(\mathcal{K}) = \mathcal{Q}$, we have $\mathcal{Q} \vDash U(\varphi)$. In view of Theorem~\ref{TEO:approx}, there is a $\triangleleft$-directed set $\Gamma_\varphi$ of PPE-sentences such that $\mathcal{Q} \vDash \bigwedge \Gamma_\varphi \leftrightarrow \varphi$. Clearly, the set $\Gamma := \bigcup_{\varphi \in \Phi} \Gamma_\varphi$ axiomatizes $\mathcal{K}$ relative to $\mathcal{Q}$. Since every $\Gamma_\varphi$ is $\triangleleft$-serial and this property is preserved by unions, the set $\Gamma$ must also be $\triangleleft$-serial.

(3)$\Rightarrow$(2). Let $\Gamma$ be a $\triangleleft$-serial set of PPE-sentences that axiomatizes $\mathcal{K}$ relative to $\mathcal{Q}$. Fix $\psi \in \Gamma$. By seriality, there is a sequence $\langle \psi_n : n \in \omega\rangle$ of elements from $\Gamma$ with $\psi_0 = \psi$ and $\psi_n \triangleleft \psi_{n+1}$ for all $n$. Since $\Gamma_\psi := \{\psi_n : n \in \omega\}$ is $\triangleleft$-directed, it has a limit $\psi_\omega$ which, in this case, is an \AEo{}-sentence. Since $\mathcal{Q} \vDash U(\psi)$, Lemma~\ref{lem:limit} yields $$\mathcal{Q} \vDash \bigwedge \Gamma_\psi \leftrightarrow \psi_\omega.$$
Clearly, the set $\{\psi_\omega: \psi \in \Gamma\}$ axiomatizes $\mathcal{K}$ relative to $\mathcal{Q}$.

(2)$\Rightarrow$(4). This is proved in \cite[Lemma~4]{CasCamVag_PreTheAeSen_2025}.

(4)$\Rightarrow$(1). This follows from \cite[Theorem~13]{CasCamVag_PreTheAeSen_2025} and item~(2) of Lemma~\ref{LEMA: K tiene la ip y cardinal de la capsula}.
\end{proof}

As mentioned in the introduction, Theorem~\ref{TEO:main theorem} improves on \cite[Theorem~13]{CasCamVag_PreTheAeSen_2025} in two aspects. On the one hand, it adds a first-order axiomatization missing in the original result, and on the other, it dispenses with the local smallness assumption. The latter condition can also be removed in the corresponding theorem for AE-sentences, which we restate below.

Recall from \cite[Section~5.2]{CasCamVag_PreTheAeSen_2025} that $\K$ has the
\emph{local domination property} with respect to $\Q$ if for
every $\A\in\K$, finite $S\subseteq A$, and
$a\in C_\A(S)\setminus S$, there is a finitely generated subalgebra
$\mathbf V$ of $\A$ with $S\cup\{a\}\subseteq V\subseteq C_\A(S)$
such that $\domQ(S,\mathbf{V}) = V$.

\begin{theorem}\label{TEO:finitary}
Let $\Q$ be a quasivariety and $\K\subseteq\Q$ with
$\Sop(\K)=\Q$. The following conditions are equivalent.
\begin{enumerate}
	\item $\K$ is axiomatizable relative to $\Q$
	by a set of AE-sentences.
	\item $\K$ is closed under $\HQ$, $\SC$, $\Pop$ and has the local domination property with
	respect to $\Q$.
\end{enumerate}
\end{theorem}

\begin{proof}
The implication (1)$\Rightarrow$(2) follows from \cite[Theorem~16]{CasCamVag_PreTheAeSen_2025}.
For the other implication, use the same theorem together with item~(2) of Lemma~\ref{LEMA: K tiene la ip y cardinal de la capsula}.
\end{proof}

\section{Impossibility of a local syntactic characterization}

Theorem~\ref{TEO:main theorem} provides two syntactic characterizations of the classes under consideration. The first is in terms of a particular type of infinitary sentence, while the second uses first-order sentences subject to a global condition, namely, $\triangleleft$-seriality. This raises the natural question of whether these classes can be characterized by axiomatizability using first-order sentences of a prescribed syntactic form. This is precisely the kind of characterization provided by classical preservation theorems, such as {\L}o\'s and Tarski's characterization of universal classes. However, such characterizations are not always possible. For instance, Rabin showed in \cite{Rab_ClaModSetSenIntPro_1962} that classes with the intersection property cannot be characterized by axiomatizability using sentences of a prescribed syntactic form. We conclude this note by showing that the same phenomenon occurs in our setting. 

\begin{theorem}\label{TEO:no-local-characterization}
	Let $L := \{f,0\}$ where $f$ is a binary function symbol and $0$ is a constant. No set of $L$-sentences $\Sigma$ has the property that, for every quasivariety $\mathcal{Q}$ and every subclass
	$\mathcal{K} \subseteq \mathcal{Q}$ with $\Sop(\mathcal{K}) = \mathcal{Q}$, the following are equivalent:
	\begin{enumerate}
		\item $\mathcal{K}$ satisfies the equivalent conditions of
		Theorem~\ref{TEO:main theorem}.
		\item $\mathcal{K}$ is axiomatizable relative to $\mathcal{Q}$
		by a subset of $\Sigma$.
	\end{enumerate}
\end{theorem}

\begin{proof}
Suppose such a $\Sigma$ exists. To exhibit a contradiction we revisit the construction of \cite[Example~15]{CasCamVag_PreTheAeSen_2025}. Even though the language $L$ is algebraic, the argument concerns the directed graphs determined in $L$-algebras by the relation $\rightsquigarrow$ given by: $x \rightsquigarrow y$ if and only if $f(x,y)=0$. Using this shorthand, for $n\geq1$ define the PPE-sentence
$$
\psi_n := \exists!z_1\cdots z_n\,\exists z_{n+1} \, (0 \rightsquigarrow z_1 \rightsquigarrow  \ldots \rightsquigarrow  z_n \rightsquigarrow  z_{n+1}),
$$ and put $$\Gamma := \{\psi_n: n \geq 1\}.$$ Let $\Q$ be the quasivariety axiomatized by $\{U(\psi_n): n \geq 1\}$, and let $\mathcal{K}$ be the subclass of $\mathcal{Q}$ axiomatized by $\Gamma$. Note that $\Gamma$ is $\triangleleft$-serial and $\Sop(\mathcal{K}) = \mathcal{Q}$. Thus, $\mathcal{K}$ satisfies the equivalent conditions in Theorem~\ref{TEO:main theorem}.

Let $\mathbf{A}$ be the $L$-algebra with universe $\omega$ such that $f^{\mathbf{A}}(k,k+1) := 0$ for all $k \in \omega$ and $f^{\mathbf{A}}(a,b) := 1$ in all other cases. Note that $\mathbf{A}$ belongs to $\mathcal{K}$. Given $n \geq 1$, let $\mathbf{A}_n$ be the subalgebra of $\mathbf{A}$ with universe $\{0,1,\ldots,n\}$. Observe that $\mathbf{A}_n \vDash \psi_k$ for $k < n$.

\setcounter{claim}{0}
\begin{claim}
	If $\sigma$ is an $L$-sentence such that $\mathcal{K} \vDash \sigma$ and $\mathcal{Q} \cap \Mod(\sigma)$ is closed under $\SC$, then $\mathbf{A}_1 \vDash \sigma$.
\end{claim}

We prove first that \begin{equation} \mathbf{A}_n \vDash \sigma \text{ implies } \mathbf{A}_{n-1} \vDash \sigma \label{EQ: secuencia hacia abajo} \tag{$*$} \end{equation} for all $n \geq 2$. Let $\mathbf{A}'$ be the expansion of $\mathbf{A}$ obtained by adjoining an element $n'$ with $f^{\mathbf{A}'}(n-1,n') = 0$ and equal to $1$ in the remaining cases. Let $\mathbf{A}_n'$ be the subalgebra of $\mathbf{A}'$ with universe $\{0,1,\ldots,n-1,n'\}$; clearly $\mathbf{A}_n' \cong \mathbf{A}_n$. Since $\mathbf{A}' \in \mathcal{K}$, we have that $\mathbf{A}' \vDash \sigma$. So, as both $\mathbf{A}_n$ and $\mathbf{A}_n'$ satisfy $\sigma$, by the closure under $\SC$ it follows that $\mathbf{A}_{n-1} \vDash \sigma$.

Now, since $\mathcal{K} \vDash \sigma$, by compactness, there is $m \geq 1$ such that $\mathcal{Q} \vDash \psi_m \rightarrow \sigma$. In particular, $\mathbf{A}_{m+1} \vDash \sigma$. Thus, repeatedly applying \eqref{EQ: secuencia hacia abajo} we get $\mathbf{A}_1 \vDash \sigma$, finishing the proof of the claim.

\medskip

By our assumption on $\Sigma$, there is a set $\Sigma_0 \subseteq \Sigma$ such that $\mathcal{K}  = \mathcal{Q} \cap \Mod(\Sigma_0)$. Given $\sigma \in \Sigma_0$, since the models of $\sigma$ in $\mathcal{Q}$ are closed under $\SC$, by Claim~1 we have $\mathbf{A}_1 \vDash \sigma$. Hence, $\mathbf{A}_1 \in \mathcal{Q} \cap \Mod(\Sigma_0) = \mathcal{K}$, arriving at the desired contradiction.
\end{proof}

\section*{Funding}
The second author was partially supported by PGI 24/L128 from Universidad Nacional del Sur.

\section*{AI use declaration}
The authors used ChatGPT (OpenAI) for language editing and for the
idea underlying Theorem~\ref{TEO:no-local-characterization}.
The authors verified the mathematical arguments and take full
responsibility for the final manuscript.

\end{document}